\documentclass[11pt]{article}
\usepackage[left=1in, right=1in, top=1in]{geometry}
\usepackage[toc,page]{appendix}
\usepackage[utf8]{inputenc}
\usepackage{amsfonts}
\usepackage{mathrsfs}
\usepackage[english]{babel}
\usepackage{amsmath}
\usepackage{relsize}
\usepackage{lipsum}
\usepackage{xcolor}
\usepackage[english]{babel} 
\usepackage{amsthm}
\usepackage{tikz-cd}
\usepackage{extpfeil}
\usepackage{mathtools}
\usepackage{csquotes}
\usepackage{color}
\usepackage{soul} 
\usepackage{amssymb}
\usepackage[normalem]{ulem}
\usepackage[nottoc,numbib]{tocbibind} 
\usepackage{graphicx}
\usepackage{authblk}
\usepackage{amscd}

\usepackage[colorlinks, citecolor=blue]{hyperref} 
\usepackage{bbold}

\newcommand{\id}{\on{id}}

\newcommand{\pull}{{}^*}

\newcommand{\ponepull}{p_1^*}

\newcommand{\mce}{\mc{E}}

\newcommand{\minus}{{}^{-}}

\newcommand{\hra}{\hookrightarrow}

\newcommand{\plus}{{}^{+}}

\newcommand{\omch}{\mc{O}_{\mch}}

\newcommand{\mcz}{\mc{Z}}

\newcommand{\mch}{\mc{H}}

\newcommand{\ppull}{p^*}
\newcommand{\ppush}{p_*}

\newcommand{\ipush}{i_*}

\newcommand{\bos}{\on{bos}}

\newcommand{\ot}{\mc{O}_T}

\newcommand{\wh}[1]{\widehat{#1}}

\newcommand{\mc}[1]{\mathcal{#1}}
\newcommand{\on}[1]{\operatorname{#1}}
\newcommand{\ov}[1]{\overline{#1}}

\newcommand{\pist}{\pi_*} 

\newcommand{\lgr}{\overset{\sim}{\longrightarrow}}
\newcommand{\bb}{\mathbb{C}}

\newcommand{\z}{\mathbb{Z}}

\newcommand{\Ber}{\on{Ber}}

\providecommand{\mc}[1]{\mathcal{#1}}
\providecommand{\wh}[1]{\widehat{#1}}
\providecommand{\on}[1]{\operatorname{#1}}

\providecommand{\ov}[1]{\overline{#1}}

\providecommand{\z}{\mathbb{Z}}
\providecommand{\bb}{\mathbb{C}}

\providecommand{\lgr}{\overset{\sim}{\longrightarrow}}

\newcommand{\whh}{\wh{H}}

\newcommand{\xra}[1]{\xrightarrow{#1}}

\newtheorem{theorem}{Theorem}[section]
\newtheorem{lemma}[theorem]{Lemma} 
\newtheorem{prop}[theorem]{Proposition}

\newtheorem{remark}[theorem]{Remark}

\newcommand{\inv}{{}^{-1}}

\newcommand{\dual}{{}^{\vee}}
\newcommand{\twotimes}{{}^{\times 2}}
\providecommand{\Ber}{\operatorname{Ber}}

\providecommand{\id}{\operatorname{id}}

\allowdisplaybreaks
\newcommand{\frkm}{\frak{M}}

\newcommand{\mmcomp}{\frkm \times \ov{\frkm}}

\newcommand{\hatp}{\hat{p}}

\newcommand{\spinv}{\on{Spin}(V \oplus V\dual, q)}

\newcommand{\bigwedbull}{\bigwedge^{\bullet}}

\title{A Direct Construction of Spinor-Valued Measures on Supermoduli with Ramond Punctures}
\author{Nadia Ott}
\affil{\href{mailto:nmott@imada.sdu.dk}{\texttt{nmott@imada.sdu.dk}}}
\date{}
\begin{document}
\maketitle

\begin{abstract}

Let $\frkm$ be supermoduli space of genus $g$ super Riemann
surfaces with $2r$ Ramond punctures, where $r \geq 2$.
We give a short construction (Theorem \ref{main theorem}) of a family $\mu_{f,t_0,t_1}$ of
$\on{Spin}(10)$-invariant global sections of
$\omega_{\mch} \otimes \mce$, where $\mch$ is an \'etale cover
of $\mmcomp$ and $\mce$ is a vector bundle on $\mch$ with a $\on{Spin}(10)$-action.  
The construction uses the super Mumford isomorphism,
the super period map, and the natural pairing on its target.
For a particular choice of parameters, we recover (Theorem \ref{comparison main theorem}) the
measure recently constructed in \cite{D}. 

In the appendix, we prove that the measure constructed in [DO] extends to a finite étale cover of the quasi-diagonal.  
\end{abstract}

\section{Introduction}

In a recent pre-print \cite{D}, Donagi constructs what he calls a \emph{spinor-valued geometric measure} on the supermoduli space $\frkm$ of genus $g$ super Riemann surfaces with $2r$ Ramond punctures. This refers to a specific section
\[ \mu_\mce \in \Gamma(\mc{H}, \omega_{\mc{H}} \otimes \mce)\]
where $p: \mc{H} \to \frkm \times \ov{\frkm}$ is an \'etale covering of the product of $\frkm$ and its complex conjugate $\ov{\frkm}$, and $\mce$ is a vector bundle on $\mch$ with a specified $\on{Spin}(10)$-action under which $\mu_\mce$ is invariant, Theorem 8.7 of \cite{D} \footnote{We consider the case without NS punctures.
In the notation of \cite{D}, our $\mce$ is isomorphic to
$\mce_{\mathrm{ext}}^\vee$ and $\mu_\mce$ is denoted by
$\widehat{\mu}$. See \cite[Theorem 1.1 and (7.5)]{D}.}. See Section \ref{sec:E} for a definition of $\mce$ and the $\on{Spin}(10)$ action on it.

Our construction uses two arguments from  Section 8 in \cite{D}: (1) the construction of a certain maximal isotropic subbundle, and (2) a linear algebra argument which gives conditions for a spin invariant map to from the maximal isotropic subspace. We use these two ingredients together with the super Mumford isomorphism to construct our family of measures directly, avoiding the Grassmannians and complexes used in \cite{D}.

In the appendix of this paper, we consider the question left open in \cite{DO} if the  measure constructed therein extends to the quasi-diagonal. In Proposition \ref{extension to qdig} we prove it extends after passing to a finite \'etale cover of the quasi-diagonal. 
We also prove that when treated as a section of $\mch$, it is Spin-invariant taking values in a certain subbundle of $\mce$. 

\section{Preliminaries} \label{sec: terminology}

Let $\frkm:= \frkm_{g,n,2r}$ be supermoduli space of genus $g$ super Riemann surfaces with $n$ NS and $2r$ Ramond punctures.

\paragraph{Super Mumford isomorphism and the super period maps.} 
Throughout this section, $\frkm=\frkm_{g,0,2r}$. 
The measures constructed in \cite{DO, FKP2} use the same three ingredients: (1) The super Mumford isomorphism,
\begin{equation}
    \omega_{\frkm} \cong \Ber^5(R \pist \omega_{X/\frkm}),\label{mumford iso}
\end{equation}
where $\pi: X \to \frkm$ is the universal supercurve,  (2) a super period map
\[ P=(P\plus, P \minus) : \pist \omega' \to \Lambda\]
and (3) a super symplectic pairing $J=(J \plus, J \minus)$ on $\Lambda$. 
Here $\omega'$ is the extended Berezinian sheaf, and 
\[ \Lambda= (R^1 \pist \z \otimes \mc{O}_{\frkm}) \oplus \pist i_* \mcz_{R/\frkm}^1,\]
where $\mcz_{R/\frkm}^1$ is the sheaf of closed one-forms on the Ramond divisor $i: R \hra X$. 
When $r=0$, then $\Lambda= R^1 \pist \z \otimes \mc{O}_{\frkm}$, $\pist \omega'= \pist \omega$, $P$ is basically the ordinary period map, and $J=J \plus$ is the ordinary cup product pairing on cohomology. 
The super period map and the pairing $J$ when $r>0$ are defined in \cite{DO}.

We will treat $P$ as a morphism of vector bundles of rank $g|r$ and $2g|2r$ respectively. This is a simplification because, while the target $\Lambda$ is honestly a vector bundle on all of $\frkm$, $\pist \omega'$ fails to be locally free along the so called \emph{bad-locus} $B \subset \frkm$. Furthermore, the super period map $P$ is not injective along $B$. But these problems are dealt with in detail in the cited sources.

\paragraph{Definition of $\mch$.} We let $p: \mch \to\mmcomp$ denote the \'etale cover whose objects are triples
$(X_1, X_2, \kappa)$, where $(X_1, X_2) \in \mmcomp$ and $\kappa: H^1(X_1, \z) \cong H^1(X_2, \z)$ is a group homomorphism satisfying
\[ J_2^+(\kappa(s), \kappa(t))= - J_1^+(s,t).\]

Let $X_1 \to \mch$ and $X_2 \to \mch$ denote the pullback of the universal curves $X \to \frkm$ and $\ov{X} \to \ov{\frkm}$ along the projections $\mch \to \frkm$ and $\mch \to \ov{\frkm}$.  

For $a \in \{1,2\}$, set
\[ P_a=(P_a \plus, P_a \minus): \pist \omega_{X_a/\mch}' \to \Lambda_a\]
to denote super period maps of $X_a$, where
\[ \Lambda_a= (\Lambda_a \plus, \Lambda_a \minus) = (R^1\pist \z \otimes \omch) \oplus \pist \ipush \mcz_{R_a/\mch}^1.  \]
Henceforth set $\ell_a=\pist \ipush \mcz_{R_a/\mch}^1$. The point of  $\kappa$, is so that we can define a pairing between $\Lambda_1 \plus$  and $\Lambda_2 \plus$ as the composition
\[ J_{\kappa}\plus:\Lambda_1 \plus \otimes \Lambda_2 \plus \xra{\id \otimes \kappa \inv} \Lambda_1 \plus \otimes \Lambda_1 \plus  \xra{J_1 \plus} \ot. \]

\subsection{Definition of $\mce$ and Spin-invariance}\label{sec:E}

\paragraph{Linear algebra} Let $V$ be a complex vector space. The direct sum $V \oplus V \dual$ has a canonical quadratic form
\[ q: V \oplus V \dual \to \bb, \qquad (v,\lambda) \mapsto \lambda(v).\]
Set $S:=\Lambda^{\bullet} V$ and define
\[ c: V \oplus V \dual \to \on{Hom}_{\bb}(S,S), \qquad (v, \lambda) \mapsto (s \mapsto v \wedge s - \iota_{\lambda}(s)),\]
where $\iota_{\lambda}$ is the contraction map on $S$.
Since $c(w)^2 = -q(w) \id_S$ for all $w \in V \oplus V\dual$, $c$ factors through
\[ c: \on{Cl}(V \oplus V\dual, q) \to \on{Hom}_{\bb}(S,S).\]
This is called the Clifford action on $S$.
Recall that
\begin{equation}
    \on{Spin}(V \oplus  V \dual,q)=\{w_1 w_2 \cdots w_{2k} \ | \ w_i \in V \oplus V\dual, q(w_i)=1 \}.
\end{equation}
The restriction of $c$ to $\on{Spin}(V \oplus V \dual, q)$ preserves the parity of the degree.
This gives the two \emph{half-spin representations} on
\[ S \plus = \Lambda^{even} V, \qquad S^- = \Lambda^{odd} V. \]

\paragraph{Definition of $\mce$.} Fix a five-dimensional complex vector space $V$ and  positive-definite hermitian form $h$ on $V$. Then $\on{Spin}(V \oplus V\dual,q) \cong \on{Spin}(10, \bb)$, and the hermitian form $h$ picks out the subgroup $\on{Spin}(10)$ of $\on{Spin}(10, \bb)$.

Using the notation from the previous section, define 
\begin{equation} \label{definition of E} \mce:= \bigotimes_{i=1}^{2r} \bigg  [ (\omch \otimes S \plus) \oplus (\ell_{1,i} \otimes S \minus) \bigg ] \otimes \bigotimes_{i=1}^{2r}\bigg  [ (\omch \otimes (S \plus) \dual) \oplus (\ell_{2,i} \otimes (S \minus) \dual) \bigg ], \qquad \ell_a=  \pist \ipush \mcz_{R_a/\mch}^1  \end{equation}
There is a natural $\spinv$ action $\rho$ on $\mce$. Namely for each $g \in \on{Spin}(V \oplus V^\vee,q)$, define
\[
\begin{aligned}
\rho(g,-)
={}& \bigotimes_{i=1}^{2r}
\Big[
  \big(\mathrm{id}_{\mathcal O_{\mathcal H}} \otimes \rho_+(g)\big)
  \oplus
  \big(\mathrm{id}_{\ell_{1,i}} \otimes \rho_-(g)\big)
\Big] \\
&\otimes \bigotimes_{i=1}^{2r}
\Big[
  \big(\mathrm{id}_{\mathcal O_{\mathcal H}} \otimes \rho_+(g^{-1})^\vee\big)
  \oplus
  \big(\mathrm{id}_{\ell_{2,i}} \otimes \rho_-(g^{-1})^\vee\big)
\Big].
\end{aligned}
\]

The restriction of $\rho$ to the subgroup $\on{Spin}(10) \subset \spinv$ picked out by $h$ is the $\on{Spin}(10)$ action on $\mce$ we referred to in the introduction.

\paragraph{Spin invariance.}
Let $V$ be a five-dimensional complex vector space, and set $S=\bigwedge^\bullet V$. 
Let $A$ be some other complex vector space. 
Up to choosing a basis for $A$, the $\spinv$-action on $S\dual$  extends to a $\spinv$-action on $\wedge^{\bullet} (A \otimes V\dual)$. 
Indeed,
choose a basis $e_1,\dots,e_{m}$ of $A$ so that we have an isomorphism 
\[ f_e: A\otimes V\dual\lgr\bigoplus_{i=1}^{m} V\dual, \quad \sum_{i=1}^{m}e_i\otimes \lambda_i \mapsto (\lambda_1,\dots,\lambda_m)
\]
Next take $\wedge^\bullet f_e$, to get an isomorphism
\[
\bigwedge^\bullet f_e:\bigwedge^\bullet(A\otimes V\dual)
\xrightarrow{\sim}
\bigwedge^\bullet\!\left(\bigoplus_{i=1}^{m}V\dual\right) =
\bigotimes_{i=1}^m\bigwedge^\bullet V\dual
=(S\dual)^{\otimes m}.
\]

\begin{lemma}[Donagi, Lemma~8.4] \label{from Ron}
Let $A$ be a complex vector space of dimension $4r$ with a nondegenerate
symmetric bilinear pairing $b:A\otimes A\to\bb$, let $K \subset A$ be maximally isotropic with respect to $b$, and let
$j:K\hookrightarrow A$ be the inclusion. 
Note $\dim K=2r$.

Let $V$ be a five-dimensional complex vector space with the natural $\spinv$-action $\spinv\to\on{GL}(\bigwedbull V\dual)=\on{GL}(S\dual)$. Let $\sigma_e$ be the induced $\spinv$ action on
$\bigwedbull (A \otimes V\dual)$, with respect to an orthonormal basis $e$ of $A$. Then the induced map
\[
F_e:\det(K\otimes V\dual)= \wedge^{10r} (K \otimes V\dual)
\xrightarrow{\;\bigwedge^{10r}(j\otimes\id_{V\dual})\;}
\bigwedge^{10r}(A\otimes V\dual)
\hookrightarrow
\bigwedge^\bullet(A\otimes V\dual),
\]
where the second arrow is the canonical inclusion, is Spin-invariant, i.e.,
$\sigma_e(g)\circ F_e=F_e$ for every
$g\in\on{Spin}(V\oplus V^\vee,q)$.
\end{lemma}

Set 
$E:=S^{\otimes 2r}\otimes(S\dual)^{\otimes 2r}$. We can use $F_e$ to construct a (family) of $\spinv$-invariant morphism
\begin{equation} \label{spin invariant before}
(\det K)^5\otimes(\det A)^{-5}\longrightarrow E,
\end{equation}

Since $\dim K=2r$ and $\dim V\dual=5$, we have
\[
(\det K)^5\cong
\det(K\otimes V\dual)\otimes(\det V\dual)^{-2r}.
\]
So we can replace \eqref{spin invariant before} with the morphism
\begin{equation} \label{the main map}
\det(K\otimes V\dual)\otimes(\det V\dual)^{-2r}
\otimes(\det A)^{-5}
\xra {F_e\otimes\id\otimes\id}
\bigwedbull(A\otimes V\dual)\otimes(\det V\dual)^{-2r}
\otimes(\det A)^{-5}.
\end{equation}

\begin{lemma} The target of \eqref{the main map} is isomorphic to $E$. 
\end{lemma} 

We state the following well-known linear algebra identities for reference:

\begin{enumerate}

\item \label{linear algebra: exterior direct sum}
Let $A$ and $B$ be finite-dimensional vector spaces. Then
\[
\bigwedge^k(A\oplus B)
\cong
\bigoplus_{i+j=k}\bigwedge^i A\otimes\bigwedge^j B.
\]

\item \label{linear algebra: exterior duality}
Let $A$ be a vector space of dimension $n$. The wedge product 
induces an isomorphism
$\bigwedge^{n-k}A
\xrightarrow{\sim}
\left(\bigwedge^k A\right)^\vee\otimes\det A$. 
Taking the direct sum over $k=0,\dots,n$ gives
\[
\left(\bigwedge^\bullet A\right)^\vee
\cong\bigwedge^\bullet A\otimes(\det A)^\vee.
\]

\end{enumerate}

\begin{proof} First note that the choice of basis $e$ of $A$ determines an isomorphism
$\det A \cong \bb$. 
Now we have the following sequence of isomorphisms: 
\begin{align} \label{canonical identificatoin with E}
\nonumber &\bigwedbull(A\otimes V\dual)\otimes(\det V\dual)^{-2r}
\\
\nonumber &\xrightarrow{\bigwedge^\bullet f_e\otimes\id}
\bigwedge^\bullet\left(\bigoplus_{i=1}^{4r}V\dual\right)
\otimes(\det V\dual)^{-2r}
\\
&\cong
\nonumber (S\dual)^{\otimes 4r}\otimes(\det V\dual)^{-2r}
&&\text{by (\ref{linear algebra: exterior direct sum})}
\\
&\cong
\nonumber \bigwedge^\bullet\left(\bigoplus_{i=1}^{2r}V\dual\right)
\otimes(S\dual)^{\otimes 2r}
\otimes\det\left(\bigoplus_{i=1}^{2r}V\dual\right)^{-1}
&&\text{by (\ref{linear algebra: exterior direct sum})}
\\
&\cong
\left(\bigwedge^\bullet
\left(\bigoplus_{i=1}^{2r}V\dual\right)\right)\dual
\otimes(S\dual)^{\otimes 2r}\nonumber
&&\text{by (\ref{linear algebra: exterior duality})}
\\
&\cong
\nonumber S^{\otimes 2r}\otimes(S\dual)^{\otimes 2r}
&&\text{by (\ref{linear algebra: exterior direct sum})}
\\
&=E.
\end{align}
\end{proof}

The isomorphism \eqref{linear algebra: exterior direct sum} is clearly spin invariant, but \eqref{linear algebra: exterior duality} is \emph{not}. 
Following the idea in \cite{D}, we will use the classical Chevalley pairing to correct the failure to be spin invariant.

The idea is to compose a step of \eqref{canonical identificatoin with E} with an isomorphism
\[ W=\bigoplus_{i=1}^{2r}V\dual, \qquad T: \bigwedbull W \cong \bigwedbull W \]
such that
\[ \bigwedbull W \xra{T} \bigwedbull W \xra{\eqref{linear algebra: exterior duality}} (\bigwedbull W)\dual \otimes \det W \]
is spin invariant. 

Suppose that $T\vert_{\bigwedge^k W}=t_k\,\mathrm{id}_{\bigwedge^k W}$, with $t_k\in\mathbb C^\times$ for each $k$. From linear algebra, we know that this composition is spin invariant if and only if the scalars $t_k$ satisfy
\[ t_{k+2}=-t_k.\]
One can then show that the set of solutions is parameterized by $(\bb^{\times})^2$. 
Let us denote these by $T_{t_0,t_1}$.

Go back to \eqref{canonical identificatoin with E} and before applying \eqref{linear algebra: exterior duality} compose first with $T_{t_0,t_1} \otimes \id$ for some $t_0,t_1 \in \bb^{\times}$, and then compose \eqref{the main map} on the right with the resulting spin invariant isomorphism to $E$. 
In this way we construct a family of spin-invariant morphisms
\begin{equation} \label{the invariant family} \tau_{e,t_0,t_1}: (\det K)^5\otimes(\det A)^{-5}\to E, \qquad \forall (t_0,t_1) \in (\bb^{*})^{\times 2}\end{equation}
Note: it is possible for fixed $e$, that $\tau_{t_0,t_1}=\tau_{t_0',t_1'}$ for distinct parameters, so we are not claiming that the set of all spin invariant morphisms \eqref{the main map} is parameterized by $(\bb^{\times})^2$.

\paragraph{Spin invariance for the vector bundle $\mce$.} The linear algebra theorem \ref{from Ron} holds in the obvious form for vector bundles on superspaces: Let $T$ be a superspace, let $A$ be a rank $4r|0$ vector bundle with a non-degenerate symmetric bilinear map, and let $j: K \hra A$ be maximally isotropic subbundle. Then for any choice of local orthonormal frames for $A$, the induced map
\[ F: \det(K \otimes V\dual) \to \bigwedbull (A \otimes V\dual)\]
is $\spinv$-invariant. The theorem then also holds for $A$ of rank $0|4r$ by applying the parity reversing functor $\Pi$. 

\begin{prop} \label{the conditions for vector bundles} Let $\mce$ be the vector bundle on $\mch$ defined in \eqref{definition of E}. Let \[ (A,b)=(\ell_1 \oplus \ell_2, J_1 \minus \oplus J_2\minus), \] and let $j: K \hra A$ be a maximally isotropic subbundle. For every $x \in \mch$ there are $2^{4r}$ choices of orthonormal bases 
\[ e= (e_{1,1}, \dots, e_{1,2r}, e_{2,1}, \dots, e_{2,2r}) \]for $A_x$ such that $e_{a,i} \in \ell_{a,i,x}$. Each such choice determines an isomorphism $\phi_e: \mce_x \cong E$. 
Suppose we are given an isomorphism $f: (\det\ell_1)^5 \cong \mc{O}_{\mch}$.  
Then we have a family of spin invariant morphisms 
\[ \mu_{f, t_0,t_1}: \on{det}(K)^5 \otimes  \det(A)^{-5} \to \mce, \qquad \forall (t_0,t_1) \in H^0(\mch, \mc{O}_{\mch, \ov{0}}^*)^{\times 2}.  \]
Moreover, these maps are independent of $e$ (this is why $e$ does not appear in the subscript). 

\end{prop}

\begin{proof}Having trivialized $\det A$, choose an isomorphism
$f:(\det\ell_1)^5\xrightarrow{\sim}\mc{O}_{\mch}$.
We then have the sequence of isomorphisms 
\begin{align*}
&\bigwedbull(A\otimes V\dual)
\otimes(\det V\dual)^{-2r}
\\[6pt]
&\cong
\bigwedbull(\ell_1\otimes V\dual)
\otimes\bigwedbull(\ell_2\otimes V\dual)
\otimes(\det V\dual)^{-2r}
&&\text{by (\ref{linear algebra: exterior direct sum})}
\\[6pt]
&\cong
\bigwedbull(\ell_1\otimes V\dual)
\otimes\bigwedbull(\ell_2\otimes V\dual)
\\
&\qquad\otimes
\underbrace{
\left((\det\ell_1)^5\otimes(\det V\dual)^{2r}\right)^{-1}
}_{\displaystyle\det(\ell_1\otimes V\dual)^{-1}}
\otimes(\det\ell_1)^5
\\[12pt]
&\xrightarrow{\id\otimes f}
\underbrace{
\bigwedbull(\ell_1\otimes V\dual)
\otimes\det(\ell_1\otimes V\dual)^{-1}
}_{\displaystyle
\left(\bigwedbull(\ell_1\otimes V\dual)\right)\dual}
\otimes\bigwedbull(\ell_2\otimes V\dual)
\\[12pt]
&\cong
\left(\bigwedbull(\ell_1\otimes V\dual)\right)\dual
\otimes\bigwedbull(\ell_2\otimes V\dual)
&&\text{by (\ref{linear algebra: exterior duality})}
\\[6pt]
&\cong
\bigotimes_{i=1}^{2r}
\left(\bigwedbull(\ell_{1,i}\otimes V\dual)\right)\dual
\otimes
\bigotimes_{i=1}^{2r}
\bigwedbull(\ell_{2,i}\otimes V\dual)
&&\text{by (\ref{linear algebra: exterior direct sum})}
\\[6pt]
&\cong
\bigotimes_{i=1}^{2r}
\left(
(\mc{O}_{\mch}\otimes S^+)
\oplus(\ell_{1,i}\otimes S^-)
\right)
\\
&\qquad\otimes
\bigotimes_{i=1}^{2r}
\left(
(\mc{O}_{\mch}\otimes(S^+)\dual)
\oplus(\ell_{2,i}\otimes(S^-)\dual)
\right)
\\[6pt]
&=\mce.
\end{align*}

Here the penultimate isomorphism follows from
\[
\bigwedge^k(\ell_{a,i}\otimes V\dual)
\cong
\ell_{a,i}^{\otimes k}\otimes\bigwedge^k V\dual
\]
and the quadratic pairings on the Ramond lines, which give
\[
\ell_{a,i}^{\otimes k}\cong
\begin{cases}
\mc{O}_{\mch} & \text{if $k$ is even},\\
\ell_{a,i} & \text{if $k$ is odd}.
\end{cases}
\]

\end{proof}

\section{Family of $\mce$-valued spin invariant sections}\label{sec:measure}

In this section we construct a family of spin invariant sections of $\omega_{\mch} \otimes \mce$ using Proposition \ref{the conditions for vector bundles}.   
We use the notation established in that Proposition, continue to write $U \subset \mch$ for the of the good locus, and set
\begin{equation} \label{the map for K}
  K:=\ker\!\left[
    \pi_{1*}\omega'_{X_1/U}\oplus\pi_{2*}\omega'_{X_2/U}
    \xrightarrow{\;P_1^+-\kappa_{\mathbb C}^{-1}P_2^+\;}
    R^1\pi_{1*}\mathbb Z\otimes\mathcal O_U
  \right]
\end{equation}
and 
\[ j: K \hra A, \qquad (s,t) \mapsto (P_1 \minus s, P_2 \minus t). \]
That $j(K)$ is maximally isotropic follows from the Hodge-bilinear relations, and the Lagrangian properties of the super period map established in \cite{DO}. This was also proved in \cite[8.1]{D}. Thus, after choosing an isomorphism $f: \det(\ell_1)^5 \cong \mc{O}_{\mch}$,  we get a family of spin-invariant morphisms
\[ u_{t_0,t_1,f}: \det(K)^5 \otimes \det(A)^{-5} \to \mce. \]

We now prove that this gives a family of $\mce$-valued measures: 
\[  \omega_{\mch} \dual \to \mce  \] 
where the spin group acts trivially on $\omega_{\mch}$.   
It suffices to give an isomorphism
\[ \det(K)^5 \otimes \det(A)^{-5} \cong \omega_{U} \dual  \]
It is also enough to define this isomorphism over $U$. Indeed, by Theorem 4.2 in \cite{DO} the complement of $U$ has codimension $r \ge 2$. Thus, we can apply Hartog's theorem to 
\[ \omega_U \dual \cong \det(K)^5 \otimes \det(A)^{-5} \xra{u_{f,t_,0,t_1}} \mce \vert_U  \]
and get a spin invariant morphism over all of $\mch$.

The main tool is the super Mumford isomorphism:  Since $p: \mch \to \mmcomp$ is \'etale, it gives an isomorphism
\begin{equation} \label{pulsmi} \omega_{\mch}  \cong \Ber^5(R \pi_{1*} \omega_{X_1/\mch}) \otimes \Ber^5(R \pi_{2*} \omega_{X_2/\mch}). \end{equation}
For $a \in \{1,2\}$ set $Q_a=\ipush\mc{Z}_{R_a/T}^1$. 
Lemma 6.1 in \cite{DO} gives  an isomorphism
\[ \Ber(R \pist \omega_a) \cong \Ber(R\pist \omega_a') \otimes \Ber \inv(R\pist Q_a). \]
Over $U$, $R^1\pi_{a*}\omega_a'\cong\mc{O}_U$ and $R^1\pi_{a*}Q_a=0$, leaving us with the isomorphism
\[\omega_{\mch} \cong \Ber^5( \pi_{1*}\omega_{X_1/U}' \oplus  \pi_{2*}\omega_{X_2/U}') \otimes  \Ber^{-5}(A), \]
where $\ell_a =\pist Q_a$, and $A:=\ell_1 \oplus \ell_2$ 

Now note that $\Ber(A) \cong \mc{O}_U$ canonically: indeed, take $\Ber$ of
\[ 0 \to K \to A \to K \dual \to 0. \]

For the remaining terms, first take $\Ber$ of the short exact sequence
\begin{equation}\label{matched periods}
 0\to K\to\pi_{1*}\omega'_{X_1/U}\oplus\pi_{2*}\omega'_{X_2/U}
 \xra{\ P_1^+-\kappa_{\bb}^{-1}P_2^+\ }\Lambda_1^+\to0.
\end{equation}
to get
\[
 \Ber(\pi_{1*}\omega'_{X_1/U}\oplus\pi_{2*}\omega'_{X_2/U})
 \cong\Ber(K)\otimes\det\Lambda_1^+ 
 \cong(\det K)^{-1} \]
where we use the trivialization $\frac{1}{g!}(J_1^+)^{\wedge g}:\det\Lambda_1^+\xrightarrow{\sim}\mc{O}_U$ induced by the cup product pairing. Thus, we have an isomorphism
\begin{equation} \label{identi} \omega_{\mch} \dual \cong \det(K)^{5} \otimes \det(A)^{-5} \end{equation}

Then applying Harto's we have proved: 
\begin{theorem}
    \label{main theorem} For every choice of $f: (\det\ell_1)^5 \cong \mc{O}_{\mch}$ and $(t_0,t_1) \in H^0(\mch, \mc{O}_{\mch,0}^*)\twotimes$, we get a spin invariant morphism
\begin{equation}  \label{our measure} \mu_{f, t_0,t_1}: \omega_{\mch}  \dual \xra{\eqref{identi}} \det(K)^{5} \otimes \det(A)^{-5} \xra{u_{f,t_0,t_1}} \mce \end{equation}
and thus a spin invariant section
\[ \mu_{f, t_0,t_1} \in \Gamma(\mch, \omega_{\mch} \otimes \mce).\]
\end{theorem}

\subsection{Recovering $\mu_\mce$}

One of the main differences between our construction and the one in \cite{D} is how he identifies $(\det K)^{-5}\otimes(\det\ell_1)^5$ with $\omega_{\mch}|_U$. His identification is a composition
\[
(\det K)^{-5}\otimes(\det\ell_1)^5
\xrightarrow{\ c_0^{-1}\ } \Ber C_{\mathbf{0},\mathbf{0}}
\xrightarrow{\ \Gamma\ } \omega_{\mch}|_U.
\]
where he does use the super Mumford isomorphism to construct $\Gamma$, but the overall way he got this isomorphism is different from ours. 

Now $T_{t_0,t_1}$ acts on the component of $F_e$ of
bidegree $(10r-q,q)$ by multiplication by $t_{10r-q}$,
choosing $t_k=i^{5r-k}$ gives
\[
t_{10r-q}=i^{q-5r}.
\]
Thus, by \cite[(8.17)--(8.18), (8.26) and the calculation
following (8.27)]{D}, we find that
\[\mu_\mce= (\Gamma c_0^{-1}\otimes\id_{\mce})
(\sigma_{i^{5r},i^{5r-1}})
\]
where
\[
\sigma_{t_0,t_1}\in
\Gamma\left(U,(\det K)^{-5}\otimes
(\det\ell_1)^5\otimes\mce\right). 
\]

To identify $\mu_\mce$ from \cite{D}, we will express \eqref{our measure} in such a way that we can compare it to the expression Donagi gives for $\mu_\mce$.

Consider the sequence of isomorphisms from Proposition \ref{the conditions for vector bundles}, apply $T_{t_0,t_1}$ but do not yet apply $f$. This gives a section
\[
\sigma_{t_0,t_1}\in
\Gamma\left(U,(\det K)^{-5}\otimes
(\det\ell_1)^5\otimes\mce\right).
\]

Let $\rho$ denote the isomorphism \eqref{identi}, and let $\epsilon$ denote the isomorphism $\det(A) \cong \mc{O}$ and write out the remaining maps from that sequence
\[
\begin{aligned}
&(\det K)^{-5}\otimes(\det\ell_1)^5\otimes\mce\\
&\quad\downarrow\;\id\otimes f\otimes\id_{\mce}\\
&(\det K)^{-5}\otimes\mce\\
&\quad\downarrow\;\id\otimes(\varepsilon^{-1})^{\otimes5}
\otimes\id_{\mce}\\
&(\det K)^{-5}\otimes(\det A)^5\otimes\mce\\
&\quad\downarrow\;\rho\dual\otimes\id_{\mce}\\
&\omega_{\mch}|_U\otimes\mce.
\end{aligned}
\]

and denote the composite by
$
a_f\otimes\id_{\mce}.$

Then we can express the sections in \eqref{our measure} as
\[
\mu_{f,t_0,t_1}
=(a_f\otimes\id_{\mce})(\sigma_{t_0,t_1}).
\]

\begin{theorem}  \label{comparison main theorem} For every choice of $f$, we have \[ \mu_{\mce}=\mu_{f,c_fi^{5r},c_fi^{5r-1}}.
\]
where $c_f$ is an even invertible function on $\mch$. In particular, there exists a canonical $f_{can}$ for which 
$\mu_{\mce}=\mu_{f_{can}, i^{5r}, i^{5r-1}}$. 
\end{theorem}
\begin{proof} Since 
\[
a_f,\ \Gamma c_0^{-1}:
(\det K)^{-5}\otimes(\det\ell_1)^5
\xrightarrow{\sim}\omega_{\mch}|_U
\]
are isomorphisms of the same line bundles, $\Gamma c_0^{-1}=c_f a_f$ for some even invertible even function $c_f$ on $\mch$. Then, using our formulas above, 
\[
\begin{aligned}
\mu_{\mce}
&=(c_fa_f\otimes\id_{\mce})
\left(\sum_{q=0}^{10r}i^{q-5r}\sigma_q\right)\\
&=(a_f\otimes\id_{\mce})
\left(\sum_{q=0}^{10r}c_fi^{q-5r}\sigma_q\right).
\end{aligned}
\]
and thus $t_0=c_fi^{5r},t_1=c_fi^{5r-1}$. 

For the second statement, set $f_{can}:=c_ff$. Then $a_{f_{can}}=c_fa_f=\Gamma c_0^{-1}$ since $(\Gamma c_0 \inv) \circ a_f \inv = c_f \id_{\omega_{\mch}}$, and thus 
\[\mu_{\mce}=\mu_{f_{can},i^{5r},i^{5r-1}}.
\]

Furthermore,  $f_{can}$ is independent of our initial choice of $f$,
since for any even invertible function $g$, we have that 
\[
c_{gf}(gf)=g^{-1}c_f(gf)=c_ff.
\]
Thus, $f_{can}$ is the canonical trivialization 
from which we recover $\mu_\mce$.

\end{proof}

\section{Appendix} \label{sec: appendix}

\paragraph{Measures and the diagonal.} In \cite{DO, D, FKP1, FKP2, FKP3} the term measure
refers to a global section of the smooth canonical line bundle on $\frkm$. Note these sources do not require the section to be nowhere vanishing. 

To obtain the smooth canonical bundle on $\frkm$, which, putting aside the stacky nature of $\frkm$, and treating it as a complex supermanifold (this can be done by working on an \'etale atlas) one considers the diagonal map $\Delta:\frkm \to \mmcomp$ and lets $p_1,p_2$ denote the two projections. The image of $\Delta$ is the smooth real supermanifold underlying $\frkm$, the image is also denoted by $\Delta$. 
The smooth canonical line bundle is then recovered as $\Delta^*\left (\ponepull\omega_{\frkm}
\otimes p_2^*\omega_{\ov{\frkm}}\right)$. A measure on $\frkm$ is then any global section
\begin{equation} \label{diagonal pullback}
s \in
\Gamma\left(\frkm,\Delta^*(\ponepull\omega_{\frkm}
\otimes p_2^*\omega_{\ov{\frkm}})\right)
\end{equation}
If $\mce$ is a vector bundle on $\frkm$, then an $\mce$-valued measure is a global section of 
\begin{equation} \label{diagonal pullback E}
s_\mce \in
\Gamma\left(\frkm,\Delta^*(\ponepull\omega_{\frkm}
\otimes p_2^*\omega_{\ov{\frkm}} \otimes \mce\right)
\end{equation}

The quasi-diagonal refers to a subset $\delta \subset \mmcomp$ containing $\Delta$, but which is strictly larger. 
The objects are pairs $(X_1, X_2)$ such that the underlying curves $(C_1, C_2)$ satisfy $C_2 = \ov{C_1}$ and $D_2=\ov{D_1}$. The twisted spin curves $(L_1, \alpha_1)$ and $(L_2, \alpha_2)$ determined by $X_1$ and $X_2$ are free to vary. The objects $(X_1, X_2)$ in the diagonal $\Delta$ satisfy $X_2=\ov{X_1}$, which forces $L_2 = \ov{L_1}$ and $\alpha_2=\ov{\alpha}_1$. Thus $\Delta \subset \delta$.

The reason that the literature on measures on supermoduli space considers the quasi-diagonal is because it is the correct integration cycle for superstring theory \cite{W1,W2}.  

A measure on the unpunctured supermoduli space is defined in \cite{FKP2}. It naturally lives on the quasi-diagonal. 
A measure on supermoduli space with $2r$ Ramond punctures is defined in \cite{DO}. However, their definition does not naturally extend to the quasi-diagonal. The extension is left open in that paper. 

\paragraph{Construction of Measure.} 
The super period space $\Lambda$ contains a canonical lattice $\Lambda_{\z}$ of rank $2g|2r$ such that
\[ \Lambda_{\frkm} \cong \Lambda_{\z} \otimes \mc{O}_{\frkm}. \]
Thus, $\Lambda$ comes with a canonical conjugation map
\[ c: \Lambda_{\ov{\frkm}} \to \Lambda_{\frkm}. \]

This gives a canonical hermitian pairing
\begin{equation} \label{the pairing} \beta_{X/T}: \ponepull \pist \omega_{X/T}' \otimes p_2 \pull \pist \omega_{\ov{X}/\ov{T}}' \xra{P \otimes \ov{P}} \Lambda_{T} \otimes \Lambda_{\ov{T}}  \xra{\id \otimes c}  \Lambda_{T} \otimes \Lambda_{T} \xra{J} \mc{O}_{\Delta} \end{equation}
where every term is assumed to be restricted to the diagonal $\Delta \subset T \times \ov{T}$. 

The measures in the cited sources are defined as the composition: 
 \begin{equation} \label{measure formula} \mu: \Delta^* \left(\ponepull \omega_{\frkm} \otimes p_2 \pull \omega_{\ov{\frkm}} \right) \overset{SMI} {\cong} \Delta^* \ponepull \Ber^5(R\pist \omega_{X/\frkm}) \otimes \Delta^* p_2\pull \Ber^5(R \pist \omega_{\ov{X}/\ov{\frkm}}) \xra{\Ber^5(\beta)} \mc{O}_{\Delta}\end{equation}
where $\mc{O}_{\Delta}$ is the sheaf of smooth functions on the real superspace underlying $\frkm$. 

Note the last map $\Ber(\beta)$ is denoting the following composition: Set $B_1:= \Ber^5(R\pist \omega_{X/\frkm}')$ and $B_2:=\Ber^{5}(R \pist \omega_{\ov{X}/\ov{\frkm}}')$. Then the map is the composition
\[ \Delta^* \ponepull B_1 \otimes \Delta^* p_2\pull B_2 \xra{\id \otimes \Ber(\beta^{\flat})^{\otimes 5}} \Delta^* p_2\pull B_2 \dual \otimes \Delta^* \ponepull B_1 \xra{ev} \mc{O}_{\Delta}. \]

\begin{remark} The situation is slightly more complicated in \cite{DO} since one can not directly apply super Mumford isomorphism with $\omega'$, which is not equal to $\omega$ when $r>0$. See Lemma 6.1 in that paper. 
\end{remark}

Define $\whh$ to be the space of objects 
\[ (X_1, X_2, \kappa, \pm \phi_1, \dots, \pm \phi_{2r})\]
where $(\phi_i,- \phi_i)$ are the two possible isomorphisms $\ell_{1,i}  \cong \ell_{2,i}$ compatible with $J_a \minus$.
We sometimes write 
\[ \epsilon=(\epsilon_1, \dots, \epsilon_{2r}), \qquad \epsilon_i \in \{\pm 1\} \]
to denote the set of sign choices $(\pm \phi_1, \dots, \pm \phi_{2r})$. 

There are obvious forgetful maps $p: \whh \to \mmcomp$ and $\hatp: \whh \to \mch$ forgetting the extra data. Both maps are \'etale, $\hatp$ is \'etale of degree $2^{2r}$.

Let $X_1 \to \whh$ and $X_2 \to \whh$ also denote the pullback of the universal curves $X \to \frkm$ and $\ov{X} \to \ov{\frkm}$ to $\whh$. 
Using $\epsilon$ we can define a pairing between $\Lambda_1 \minus$  and $\Lambda_2 \minus$  as the composition 
\[ J_{\epsilon} \minus: \Lambda_1 \minus \otimes \Lambda_2 \minus \xra{\id \otimes \epsilon} \Lambda_1 \minus \otimes \Lambda_1 \minus  \xra{J_1 \minus} \mc{O}_{\whh}. \]
Thus $J_{\kappa, \epsilon}=(J_\kappa \plus , J_\epsilon \minus)$ is a pairing between $\Lambda_1$  and $\Lambda_2$.

We will refer to the subspace of objects $(X_1, X_2, \kappa_{can})$ in $\mch$ with $C_2=\ov{C_1}$ and $\kappa_{can}$ the canonical identification $H^1(C_1, \z) =H^1(C_2, \z)$ as the \emph{lifted quasi-diagonal} in $\mch$, and to the subspace of objects $(X, \ov{X}, \kappa_{can})$ as the \emph{lifted diagonal} in $\mch$. The same conditions on the objects in $\whh$, with no condition on the extra data $\epsilon$, we refer to as the lifted quasi-diagonal and lifted diagonal in $\whh$. 

Let $\pi:X\to\frkm$ be the universal supercurve and let $f_1,f_2$ be the two
projections from $\whh$ to $\frkm$ and $\ov{\frkm}$. Set
\[
 X_1=X\times_{\frkm,f_1}\whh,\qquad
 X_2=\overline X\times_{\overline{\frkm},f_2}\whh,\qquad
 \pi_a:X_a\longrightarrow\whh.
\]

Since $p$ is \'etale, $\omega_{\whh} \cong  f_1 \pull  \omega_{\frkm} \otimes f_2 \pull \omega_{\ov{\frkm}}$. Therefore, the pullback of the super Mumford isomorphism \eqref{mumford iso} to $\whh$ is the isomorphism: 
\[
\omega_{\whh}
\cong
\Ber^{5}\!\left(R\pi_{1*}\omega'_{X_1/\whh}\right)
\otimes
\Ber^{5}\!\left(R\pi_{2*}\omega'_{X_2/\whh}\right).
\]
On $\whh$, we also define the pairing
\begin{equation}
    \label{pairing on whh} 
    \beta: \ponepull \pi_{1*}\omega'_{X_1/\whh}  \otimes p_2 \pull \pi_{2*}\omega'_{X_2/\whh} \xra{P_1 \otimes P_2} \Lambda_1 \otimes \Lambda_2 \xra{J_{\kappa, \epsilon}} \mc{O}_{\whh}
\end{equation}

Define $W$ to be the maximal open subset along which $\beta$ is non-degenerate. This subset is non-empty because it contains the lift of the good diagonal in $\whh$.  
Since $\beta$ is non-degenerate on $W$,  $\beta^{\flat}$ is an isomorphism, so we can take $\Ber(\beta^{\flat})$.  
Set
\[B_1=\Ber^{5}\!\left(R\pi_{1*}\omega'_{X_1/\whh} \vert_W\right), \quad B_2=\Ber^{5}\!\left(R\pi_{2*}\omega'_{X_2/\whh} \vert_W\right), \quad b=\Ber^5(\beta^{\flat}): B_1 \to B_2\dual.\]

Consider the composition: 
\begin{equation}
    \label{measure on whh}
    \omega_{\whh} \xra{SMI} B_1 \otimes B_2 \xra{b \otimes \id} B_2 \dual \otimes B_2  \xra{ev} \mc{O}_{W}
\end{equation}
Let $u_0 \in \Gamma(W, B_1 \otimes B_2)$ denote the section determined by the inverse of the above composition. 

\begin{prop} \label{extension to qdig} The section $u_0$ extends to a section
\[ \wh{u}_0 \in \Gamma(\whh, \omega_{\whh})\]
In particular, $\wh{u}_0$ restricts to a measure along the lifted quasi-diagonal. 
\end{prop}

\begin{proof} Set $\mce_a= \pi_{a,*} \omega_{X_a/\whh}'$ for $a \in \{1,2\}$. These are vector bundles of rank $g|r$ on the pre-image of $U \times \ov{U} \subset \mmcomp$.  Denote this pre- image by $U$.  On $U$, choose local trivialization $t_a:\mce_a \cong \mc{O}_{U}^{g|r}$, and let  
$\left(\begin{smallmatrix}A&B\\ C&D\end{smallmatrix}\right)$ be the local matrix representation of $\beta^{\flat}: \mce_1 \to \mce_2 \dual$. Apply $\Ber^{-5}$ to this matrix, to get \[ q= \bigl(\det(D-CA^{-1}B)/\det A\bigr)^5. \] The bosonic reduction $A_{\bos}$ of the block $A$ is matrix representing the usual Hodge pairing: 
\[  (\omega, \eta) \to \int \omega \wedge \eta. \] This is pairing well-known to be non-degenerate, and so $A_{\bos}$ is invertible. Thus, $\det^5A$ is invertible, and  $\bigl(\det(D-CA^{-1}B)/\det A\bigr)^5$ is holomorphic. Using the same argument as in \cite{DO}, one can show that the collection of functions $q$ agree on all overlaps of the chosen trivializing cover, and give a global section of  $\omega_{\mch} \vert_UU$. 

This global function extends across $\mch \setminus U = p \inv(B \times \ov{B})$. Indeed, the bad locus $B \times \ov{B}$ as codimension $r\ge2$ by Theorem 4.1 of \cite{DO}, and since $p$ is \'etale, its pre-image has the same codimension in $\whh$. Thus, we can apply Hartogs' theorem and extend to a global section of $\omega_{\whh}$.  
\end{proof}

\paragraph{Comparison with the $\mce$-valued section}

The map $p: \whh \to \mch$ is \'etale, so $\omega_{\whh} \cong \ppull \omega_{\mch}$. The projection formula gives
\[ \Gamma(\whh, \omega_{\whh}) \cong \Gamma(\mch, \omega_{\mch} \otimes \ppush \mc{O}_{\whh}) \]
where 
    \[ \ppush \mc{O}_{\whh} \cong \bigotimes_{i=1}^{2r} \big[\mc{O}_{\mch} \oplus (\ell_{1,i} \otimes \ell_{2,i})\big] .\]

Set $\mce_0:=\ppush \mc{O}_{\whh}$.
If we compare the expression for $\mce_0$ with the vector bundle 
\begin{equation} \mce:= \bigotimes_{i=1}^{2r} \bigg  [ (\omch \otimes S \plus) \oplus (\ell_{1,i} \otimes S \minus) \bigg ] \otimes \bigotimes_{i=1}^{2r}\bigg  [ (\omch \otimes (S \plus) \dual) \oplus (\ell_{2,i} \otimes (S \minus) \dual) \bigg ]  \end{equation}
on $\mch$ we find that
\[ \mce_0 \subset \mce. \]

\end{document}